\documentclass[reqno]{amsart}
\usepackage[margin = 1.5in]{geometry}
\usepackage{amsmath, amssymb, amsthm, fancyhdr, verbatim, graphicx}
\usepackage{enumerate}
\usepackage{comment}
\usepackage[dvipsnames]{xcolor}
\usepackage[all]{xy}
\usepackage[dvipsnames]{xcolor}
\usepackage{mathrsfs}
\usepackage{tikz-cd}
\usepackage{framed}
\usepackage[hidelinks, pagebackref]{hyperref}
\hypersetup{colorlinks=true, linkcolor=magenta,citecolor=cyan}
\usepackage[titletoc]{appendix}
\usepackage{bbm}
\usepackage{lipsum}
\usepackage{adjustbox}
\usepackage{mathfyz}
\usepackage{mathzyw}
\usepackage{envi}
\usepackage{stmaryrd}
\usepackage{leftindex}
\usepackage[english]{babel}
\usepackage{MnSymbol}
\DeclareSymbolFont{AMSbx}{U}{msb}{m}{n}
\DeclareMathSymbol{\amslneq}{\mathrel}{AMSbx}{"0C}
\numberwithin{equation}{section}

\makeatletter
\def\th@remark{%
  \thm@headfont{\bfseries}%
  \normalfont
  \thm@preskip \thm@preskip 
  \thm@postskip\thm@preskip
}
\def\imod#1{\allowbreak\mkern5mu({\operator@font mod}\,\,#1)}
\makeatother

\title{An upper bound for the codegree graph, and triangle-free codegree graphs}
\author{Samarth Das}
\address{
Department of Mathematics, The University of Texas at Austin, 2515 Speedway, PMA 8.100, Austin, TX 78712}
\email{samarthdas@utexas.edu}

\author{Thomas Kunz}
\address{Department of Mathematics, University of Minnesota, 127 Vincent Hall, 206 Church Street SE, Minneapolis, MN 55455}
\email{kunz0119@umn.edu}

\author{Liam May}
\address{Department of Mathematics, Massachusetts Institute of Technology, 77 Massachusetts Avenue, Cambridge, MA 02139, USA}
\email{liammay2@mit.edu}

\author{Merlin Phillips}
\address{Department of Mathematics, University of Minnesota, 127 Vincent Hall, 206 Church Street SE, Minneapolis, MN 55455}
\email{phill641@umn.edu}

\author{Yong Yang}
\address{Department of Mathematics, MCS 470, 601 University Drive, San Marcos, TX 78666-4684}
\email{yang@txstate.edu}

\begin{document}

\begin{abstract}
For a finite group $G$ and $\chi$ an irreducible character of $G$, the codegree $\operatorname{cod}(\chi)$ is defined as $|G:\ker\chi|/\chi(1)$. The prime divisor graph of a set of integers has vertex set equal to the prime divisors of elements of the set, and $p$ and $q$ share an edge if and only if $pq$ divides some element of the set. In \cite{isaacs2011elementorders} it was discovered that the prime divisor graph $\Delta(G)$ over the set of element orders has a strong connection to the prime divisor graph $\Gamma(G)$ over the set of character codegrees; namely, the vertex sets are equal and $\Delta(G) \subseteq \Gamma(G)$. In this paper, we expand upon that connection by further constraining the structure of $\Gamma(G)$ in terms of $\Delta(G)$. We use this result among others to progress the classification of groups with triangle-free $\Gamma(G)$, completing it for groups with low Fitting lengths.
\end{abstract}

\maketitle
{\let\thefootnote\relax\footnotetext{Preprint of an article submitted for
consideration in Journal of Algebra and Its Applications \copyright\ 2026
copyright World Scientific Publishing Company,
\url{https://www.worldscientific.com/worldscinet/jaa}}}

\section{Introduction}\label{sec:lit_rev}

In this paper, all groups are finite. Given a group $G$, there are several well-known graphs assigned to $G$. The present focus is on the so-called \emph{element-order graph} (also \emph{prime graph} or \emph{Gruenberg-Kegel graph}), and the \emph{character codegree graph} (also \emph{codegree graph}). The former will be denoted $\Delta(G)$, and the latter $\Gamma(G)$. These are special cases of the \emph{prime divisor graph} of a finite set of integers $X$, which has as its vertex set the prime divisors of elements of $X$, and an edge between distinct primes if and only if their product divides an element of $X$. The graph $\Delta(G)$ is the prime divisor graph on the set of element orders of $G$. The graph $\Gamma(G)$ is the prime divisor graph on the set $\operatorname{cod}(G)$ of codegrees of irreducible characters of $G$, where the codegree $\cod(\chi)$ of an irreducible character $\chi$ of $G$ is defined as \[
\cod(\chi) = \frac{|G:\ker \chi|}{\chi(1)},
\]
as in \cite{QianWangWei2007}. The relationship between $\Delta(G)$ and $\Gamma(G)$ has been well studied. For instance, Isaacs proves in \cite{isaacs2011elementorders} that for any element $g$ of $G$, there exists an irreducible character $\chi$ of $G$ such that all primes dividing the order of $g$ also divide the codegree of $\chi$. Therefore $\Delta(G)$ is a spanning subgraph of $\Gamma(G)$, written\[
\Delta(G) \subseteq \Gamma(G).\tag{1}\label{tag:1}
\]
In Section 2 we expand upon this result. We first clarify the lower bound, proving that the codegree graph must contain the complete graph on primes dividing $|G/\operatorname{Sol}(G)|$. We go on to prove that the square graph of the element order graph is an upper bound on the codegree graph, excluding the aforementioned $|G/\operatorname{Sol}(G)|$-dividing vertices. This restricts the structure of the codegree graph if the element order graph is known, and introduces sufficient conditions under which the inclusion $(\ref{tag:1})$ is an equality. In Section 3, we turn our attention to the classification of groups with triangle-free codegree graphs, as posed in \cite{Qian2023CharacterCodegrees}. We show that there are only three possible codegree graphs which remain unclassified; these cases are completed for Fitting length $\ell_F(G) \le 2$. 
% \textcolor{red}{One sufficient criterion, for solvable groups, is given in Prop. 3.4 of \cite{liu2025tworesults}.}

% \begin{prop}[\cite{liu2025tworesults}]\label{prop:YY-key-lemma}
%     Let $G$ be a solvable group such that for every minimal $N\trianglelefteq G$, $N$ is a Sylow subgroup and $|G / F(G)|$ is squarefree. Then $\Delta(G) = \Gamma(G)$.
% \end{prop}
Before going on, we cite a result from the literature that will prove helpful throughout.
\begin{prop} \label{GK+}
    Let $G$ be a finite solvable group. Then $\Delta(G)$ is disconnected if and only if $G$ is Frobenius or 2-Frobenius. In this case, $\Delta(G)$ has two connected components, both of which are complete graphs on their vertex sets.
\end{prop}
\begin{proof}
    The Gruenberg-Kegel theorem in~\cite{williams1981primegraph} is the forward direction. The backwards direction, and remaining conclusions, can be found in Proposition 1.7 of~\cite{dolfi2010vanishing}.
\end{proof}
\section{Strengthening the Graph Containment}

In this section, we provide a strengthening of the containment $(\ref{tag:1})$ of the element order graph in the codegree graph. For a finite graph $\Gamma$, recall that $\Gamma^2$ is the graph on the same vertex set as $\Gamma$ in which two distinct vertices are adjacent if their distance in $\Gamma$ is at most $2$. Also, $\pi(G)$ is the set of primes dividing $|G|$, and $K_X$ denotes the complete graph whose vertices are the elements of $X$. The main result of this section can be stated as follows.

\begin{thm}\label{thm:GE<GC<GE^2}
%    Let $G$ be a solvable group. Then \[
%        \Delta(G) \le \Gamma(G) \le \Delta(G)^2.
%    \]
Let G be a finite group, and define $\gamma(G):=\pi(G/\operatorname{Sol}(G))$. Then \[
\Delta(G) \cup K_{\gamma(G)}\subseteq \Gamma(G) \subseteq \Delta(G)^2 \cup K_{\gamma(G)}.
\]
In particular, if G is solvable, \[
    \Delta(G) \subseteq \Gamma(G) \subseteq \Delta(G)^2.
\]
\end{thm}

\begin{proof}
    The first inclusion combines the main theorem of \cite{isaacs2011elementorders} with Proposition~\ref{prop:K-gamma-inclusion}. The second inclusion is Proposition~\ref{prop:GC<GE^2}.
\end{proof}

Recall that for a prime $p$, the largest normal $p$-subgroup of $G$ is denoted $O_p(G)$, and the set of Sylow $p$-subgroups is denoted $\Syl_p(G)$. The Fitting subgroup $F(G)$ is the largest nilpotent normal subgroup, and can be written $F(G) \cong \prod_p O_p(G)$, taken over all $p$ in $\pi(G)$. The largest normal solvable subgroup is denoted $\operatorname{Sol}(G)$, and we have $\operatorname{Sol}(G)=1$ if and only if $F(G)=1$. We will use the following lemmas.

\begin{lemma}[Lemma 2.5, \cite{ChenDuLi2025CodegreeGraphs}]\label{lemma:2.5-CDL}
Let $P\in\operatorname{Syl}_p(G)$ and $N\trianglelefteq G$, and suppose that $P$ has a fixed-point-free action on $N$. Then for any irreducible character $\chi \in \Irr(G)$ with $N\not\le \ker\chi$, we have $p\nmid \cod \chi$.
\end{lemma}

\begin{lemma} [Remark 2.3, \cite{Ahanjideh2020}] \label{lemma:A-R2.3}
    If $N \trianglelefteq G$ then $\operatorname{cod}(G/N) \subseteq \operatorname{cod}(G)$, and thus $\Gamma(G/N) \subseteq \Gamma(G)$.
\end{lemma}

%\end{lemma}
\begin{lemma} [Proposition 2.5, \cite{Ahanjideh2020}]
    Let $M\trianglelefteq G$ with $F(M) = 1$. If $p$ and $q$ are two distinct prime divisors of $|M|$, then
there exists $\chi \in \operatorname{Irr}(G \mid M)$ such that $pq \mid  \operatorname{cod}(\chi)$.
\end{lemma}
Setting $M=G$ gives the following corollary, which is all we will need:
\begin{cor} \label{lemma:A-P2.5}
    Let $F(G) = 1$. If $p$ and $q$ are two distinct prime divisors of $|G|$, then
there exists $\chi \in \operatorname{Irr}(G)$ such that $pq \mid  \operatorname{cod}(\chi)$.
\end{cor}

%\begin{lemma} \label{lemma:A-P2.5}
%    Let $F(M) = 1$. If $p$ and $q$ are two distinct prime divisors of $|M|$, then
%there exists $\chi \in \operatorname{Irr}(M)$ such that $pq \mid  \operatorname{cod}(\chi)$.
%\end{lemma}
%\begin{proof}
%    This is~\cite{Ahanjideh2020} Proposition 2.5 with $G=M$.
%\end{proof}

%\begin{lemma} \label{lemma:FPF P-sylow}
%    Let $G$ be a group, and suppose we have $p,q\in\pi(G)$ with $pq$ not an edge of $\Delta(G)$. Let $N\trianglelefteq G$ be a normal $q$-subgroup. The the centralizer $C_N(x)$ is trivial for all $p$-elements $x$ in $G$. 
%\end{lemma}
%\begin{proof}
%    Suppose $y\in C_N(x)$ is nontrivial. By taking suitable powers of $x$ and $y$, we may assume that the orders of $x$ and $y$ are respectively $p$ and $q$. Since $x$ and $y$ commute, the order of $xy$ is $pq$, a contradiction. 
%\end{proof}

\begin{lemma} \label{lemma:FPF P-sylow}
    Let $G$ be a group, and suppose we have $p,q\in\pi(G)$ with $pq$ not an edge of $\Delta(G)$. Then the centralizer $C_G(x)$ is a $q'$-group for all nontrivial $p$-elements $x \in G$. In particular, if $N\le G$ is a $q$-group, then $C_N(x)$ is trivial.
\end{lemma}
\begin{proof}
    Suppose for the sake of contradiction that $q$ divides the order of some $y\in C_G(x)$. Then there exists $y' \in C_G(x)$ with order $q$. Since $x$ and $y'$ commute and have coprime orders, $pq$ divides the order of $xy'$, thus $pq$ is an edge of $\Delta(G)$, contradiction.

    Thus, every $g\in C_G(x)$ has trivial $q$-part. As $C_N(x)\subseteq C_G(x)$ consists of only $q$-elements, it is trivial.
\end{proof}
%Equivalently, no nontrivial $q$-element of $G$ commutes with $x$. In particular, if $N\le G$ is a $q$-group, then $C_N(x)$ is trivial.

\begin{prop} \label{prop:K-gamma-inclusion}
    If $p,q \in \gamma(G)$, then $pq \in \Gamma(G)$. That is, $K_{\gamma(G)} \subseteq \Gamma(G)$.
\end{prop}
\begin{proof}
    Let $H=G/\operatorname{Sol}(G)$, and let $p,q \in \gamma(G)=\pi(H)$. Then $\operatorname{Sol}(H) = 1$, so $F(H)=1$. Thus by Corollary~\ref{lemma:A-P2.5}, there exists $\chi \in \operatorname{Irr}(H)$ with $pq \mid \operatorname{cod}(\chi)$. That is, $pq \in \Gamma(H)$. Thus by Lemma~\ref{lemma:A-R2.3}, $pq \in \Gamma(G)$.
\end{proof}
\begin{prop} \label{prop:GC<GE^2}
    Let $p \neq q \in \pi(G)$ with $pq \in \Gamma(G)$ and $d_{\Delta(G)}(p,q) \ge 3$. Then $p,q \in \gamma(G)$. That is, $\Gamma(G) \subseteq \Delta(G)^2 \cup K_{\gamma(G)}$.
\end{prop}
\begin{proof}
    We argue by induction on $|G|$, noting that the hypothesis is vacuous for the trivial group. Fix $G$ and $p,q$ as in the hypothesis, and let $\chi \in \operatorname{Irr}(G)$ such that $pq \mid \operatorname{cod}(\chi)$. Let $t \in \pi(G)$. By the distance condition, we have that either $pt$ or $qt$ is a non-edge of $\Delta(G)$; we shall assume that $pt$ is, as the other case is exactly symmetric (for $t=p$ or $q$, the non-edge $pq$ should be considered). Let $P \in \Syl_p(G)$. By Lemma~\ref{lemma:FPF P-sylow}, $P$ acts fixed point freely on $O_t(G)$. By the contrapositive of the conclusion of Lemma $\ref{lemma:2.5-CDL}$, it follows that $O_t(G) \le \ker(\chi)$. Since this is true for all $t \in \pi(G)$, we have that $\prod_{t \in \pi(G)}O_t(G)=F(G) \le \ker (\chi)$. If $F(G)=1$, then $\operatorname{Sol}(G)=1$, so $\gamma(G)=\pi(G)$ and the case is trivial. If $F(G)=G$ then we get $G \le\ker(\chi)$ so $\operatorname{cod}(\chi)=1$, contradicting $pq \mid \operatorname{cod}(\chi)$. Thus $F(G)$ is a nontrivial proper normal subgroup of $G$. Thus for $\bar{G}=G/F(G)$ we have $|\bar{G}| < |G|$, so the induction hypothesis applies. To make use of it, we now prove its assumptions.

     $\chi$ is inflated from a character $\overline \chi$ of $\overline G$. Since $F(G) \le \ker (\chi)$ and inflation preserves codegree, we have $\cod_G (\chi) = \cod_{\overline G}(\overline \chi)$. Thus $pq \mid \cod_{\overline G}(\overline \chi)$, so $pq$ is an edge of $\Gamma(\overline G)$. Element orders have the quotient subgraph property $\Delta(G/N) \subseteq \Delta(G)$, as if $k \mid |gN| \in \bar{G}$, then $k \mid |g| \in G$. Thus $d_{\Delta(\bar{G})}(p,q) \ge 3$.

     As $\bar{G}$ satisfies the assumptions of the induction hypothesis for $p,q$, we deduce that $p,q \in \gamma(\bar{G})=\pi(\bar{G}/\operatorname{Sol}(\bar{G}))$. Now notice that $$\bar{G}/\operatorname{Sol}(\bar{G})=\frac{G/F(G)}{\operatorname{Sol}(G/F(G))}=\frac{G/F(G)}{\operatorname{Sol}(G)/(F(G))}\cong G/\operatorname{Sol}(G)$$ by the third isomorphism theorem. Thus $\gamma(\bar{G})=\gamma(G)$, so $p,q \in \gamma(G)$, and thus the induction is complete.
\end{proof}

Theorem~\ref{thm:GE<GC<GE^2} has several implications, a few of which are stated here. We leave it as an open question to determine whether Theorem~\ref{thm:GE<GC<GE^2} may contribute to a strengthening of Proposition 3.4 of \cite{liu2025tworesults}.

\begin{cor}\label{cor:GCTF=GE}
   If $\Gamma(G)$ is triangle-free, then $\Delta(G) = \Gamma(G)$.
\end{cor}

\begin{proof}
    It is proved in \cite{AlizadehGhasemiGhaffarzadeh2021} that if $\Gamma(G)$ is triangle-free, $G$ is solvable. Suppose that $\Delta(G) \neq \Gamma(G)$, so there is a pair of primes $p$, $q$ in $\pi(G)$ such that $pq$ is not an edge of $\Delta(G)$ but $pq$ is an edge of $\Gamma(G)$. Then $pq$ is an edge of $\Delta(G)^2$, so $p$ and $q$ have distance $2$ in $\Delta(G)$. This is a contradiction, since the addition of the edge $pq$ therefore forms a triangle in $\Gamma(G)$.
\end{proof}
Indeed, it is a restatement of Theorem~\ref{thm:GE<GC<GE^2} for solvable groups that every edge which is in $\Gamma(G)\setminus\Delta(G)$ lies along a triangle in $\Gamma(G)$.
\begin{cor}\label{cor:GC-disc-iff-GE-disc}
    Let $G$ be a solvable group. Then $\Delta(G)$ is disconnected if and only if $\Gamma(G)$ is disconnected. In this case $\Delta(G) = \Gamma(G)$.
\end{cor}

\begin{proof}
    If $\Gamma(G)$ is disconnected, so is the spanning subgraph $\Delta(G)$. If $\Delta(G)$ is disconnected, then $\Delta(G)^2$ is disconnected, so the spanning subgraph $\Gamma(G)$ is disconnected.
    
    In the case that they are both disconnected, Proposition \ref{GK+} yields that $\Delta(G)$ is made up of two complete connected components. Take vertices $p$ and $q$ in distinct components. As $pq$ is not an edge in $\Delta(G)^2$, it follows that $pq$ is not an edge in $\Gamma(G)$. Therefore $\Gamma(G)$ has no edges between the two $\Delta(G)$ components, and since each component is complete in $\Delta(G)$, $\Delta(G)\subseteq \Gamma(G)$ implies $\Gamma(G)=\Delta(G)$.
\end{proof}

\section{Triangle-Free Codegree Graphs}\label{sec:tri-free}

It is proved in \cite{AlizadehGhasemiGhaffarzadeh2021} that if the codegree graph $\Gamma(G)$ of $G$ is triangle-free, then $G$ is solvable and $|\pi(G)|$ is at most $5$. In \cite{Qian2023CharacterCodegrees}, Qian posed the problem of classifying all finite groups $G$ with triangle-free codegree graph. 

We first enumerate the triangle-free graphs which may arise as a codegree graph using the following result.

\begin{prop}[\cite{liu2025tworesults} Proposition 3.5]\label{thm:LY-cod-graph-characterization}
    An unlabeled graph $F$ is isomorphic to the codegree prime graph of some solvable group if and only if its complement $\overline{F}$ is $3$-colorable and triangle-free.
\end{prop}

Thus the triangle-free codegree graphs are exactly the graphs with at most 5 vertices which are triangle-free, complement 3-colorable, and cotriangle-free. The graphs are the following: 

%We first enumerate the triangle-free graphs which might arise as a codegree graph. In light of Theorem~\ref{thm:GE<GC<GE^2}, we first enumerate those which may arise as an element order graph. By Theorem $2$ of~\cite{gruber2015primegraphs}, a graph arises as the element order graph of a solvable group if and only if its complement is $3$-colorable and triangle-free. We can use this constraint to list all possible triangle-free graphs $\Delta(G)$, which turn out to be exactly the graphs which are both triangle-free and cotriangle-free. From Theorem~\ref{thm:GE<GC<GE^2} and Corollary~\ref{cor:GC-disc-iff-GE-disc} it follows that this list contains all possible triangle-free graphs $\Gamma(G)$. The graphs are the following:
\[
    \varnothing, ~\mathbf K_1, ~\mathbf K_1 + \mathbf K_1, ~\mathbf K_2, ~\mathbf K_2 +  \mathbf K_1, ~\mathbf P_3, ~\mathbf K_2 + \mathbf K_2, ~\mathbf P_4, ~\mathbf C_4, ~\mathbf C_5.\tag{2}\label{tag:2}
\]

In fact, each of the (nonempty) graphs occurs as the codegree graph of infinitely many groups. We will prove this fact by constructing an infinite family of groups corresponding to each graph, a proof which doubles as a set of examples for understanding the construction of the codegree graph. We first prove the following result, which is generally useful in the construction of codegree graphs. Recall that the join $\Gamma_1 * \Gamma_2$ of graphs $\Gamma_1$ and $\Gamma_2$ is formed from $\Gamma_1 \sqcup \Gamma_2$ by adding edges $v_1 v_2$ for all $v_1\in \Gamma_1$ and $v_2\in \Gamma_2$.

%Indeed, all of the graphs listed have $3$-colorable and triangle-free complement. In fact, each occurs as the codegree graph of infinitely many groups. To see this, we first recall that the join $\Gamma_1 * \Gamma_2$ of graphs $\Gamma_1$ and $\Gamma_2$ is formed from $\Gamma_1 \sqcup \Gamma_2$ by adding edges $v_1 v_2$ for all $v_1\in \Gamma_1$ and $v_2\in \Gamma_2$.

%Although this forms a complete list of which triangle-free codegree graphs could possibly occur, it is not obvious that each of these graphs are attained by some group. We will briefly turn our attention to proving that each of these graphs in fact occur as the codegree graph of infinitely many groups. To this end, we first prove the following proposition, which describes the codegree graphs of split finite groups. This result is not unexpected, nor is it necessary for the classification problem. It is useful, however, for the codegree graph realization problem. Recall that the join $\Gamma_1 * \Gamma_2$ of graphs $\Gamma_1$ and $\Gamma_2$ is formed from $\Gamma_1 \sqcup \Gamma_2$ by adding edges $v_1 v_2$ for all $v_1\in \Gamma_1$ and $v_2\in \Gamma_2$.

\begin{prop}\label{prop:graph-of-sum}
    Let $A$ and $B$ be groups. Then $\Gamma(A \times B)$ is as follows. The vertices are $\pi(A) \cup \pi(B)$, and two primes $p$ and $q$ are adjacent if and only if one of the following holds. \begin{itemize}
        \item[(1)] $p\in \pi(A)$ and $q \in \pi(B)$.
        \item[(2)] $p\in \pi(B)$ and $q \in \pi(A)$.
        \item[(3)] $p,q \in \pi(A)$ and $p \sim q$ in $\Gamma(A)$.
        \item[(4)] $p,q \in \pi(B)$ and $p \sim q$ in $\Gamma(B)$.
    \end{itemize}
\end{prop}

The version that we use is the following corollary, which we prove, but a similar argument proves the proposition.

\begin{cor} \label{cor:prod=join}
   Let $A$ and $B$ be groups such that $\pi(A)$ and $\pi(B)$ are disjoint. Then \[
        \Gamma(A \times B) = \Gamma(A) * \Gamma(B).
    \]
\end{cor}

% \begin{cor}\label{cor:c4-family}
%     There is an infinite family of finite groups which all have codegree graph $\mathbf C_4$. 
% \end{cor}

% \begin{proof}
    % Let $C_7\rtimes C_3$ be the semi-direct product formed by the action $a \mapsto a^2$ of $C_3$ on $C_7$. Then $\Gamma(C_3\rtimes C_7) = \mathbf K_1+\mathbf K_1$ on vertices $\{3,7\}$. Also, $\Gamma(D_{2p}) = \mathbf K_1 + \mathbf K_1$ on vertices $\{2,p\}$. Take $p \ge 11$ prime. Then $\Gamma(D_{2p}\oplus (C_7\rtimes C_3)) = \mathbf C_4$ by Proposition~\ref{prop:graph-of-sum}.
% \end{proof}

% \begin{cor}
%     There is an infinite family of finite groups which all have codegree graph $\mathbf P_3$.
% \end{cor}

% \begin{proof}
%     Let $C_7\rtimes C_3$ be as above. Then $\Gamma(C_p\oplus(C_7\rtimes C_3)) = \mathbf P_3$ for $p\ge 11$ prime.
% \end{proof}

\begin{proof}
    Set $G = A \times B$. First we will show that \[
        \Gamma(G) \subseteq \Gamma(A)*\Gamma(B). \tag{$\star$}\label{tag:*}
    \]
    
    Recall that $\Irr(G) = \{\chi_1 \otimes \chi_2 \mid \chi_1 \in \Irr(A),\;\chi_2 \in \Irr(B)\}$. The codegree is computed \[  
        \cod_G(\chi_1\otimes \chi_2) = \frac{|G|}{|\ker_G(\chi_1\otimes \chi_2)|\chi_1(1)\chi_2(1)}.
    \]
    Since $\ker_{A}(\chi_1)\times\ker_{B}(\chi_2) \le \ker_G(\chi_1\otimes \chi_2)$, it follows that\[
        \cod_G(\chi_1\otimes \chi_2) \;\big\vert\; \frac{|G|}{|\ker_{A}(\chi_1)\times \ker_{B}(\chi_2)|\chi_1(1)\chi_2(1)}
    \]
    where the right hand side equals \[
        \frac{|A|}{|\ker_{A}(\chi_1)|\chi_1(1)}\cdot\frac{|B|}{|\ker_{B}(\chi_2)|\chi_2(1)} = \cod_{A}(\chi_1)\cod_{B}(\chi_2).
    \]
    Consequently, any non-edge of $\Gamma(A)$ or $\Gamma(B)$ cannot be an edge in $\Gamma(G)$, which proves (\ref{tag:*}).

    Now we show the reverse inclusion \[
        \Gamma(A)*\Gamma(B) \subseteq \Gamma(G). \tag{$\star\star$}\label{tag:**}
    \]
    First note that $\Gamma(A)\sqcup \Gamma(B) \subseteq \Gamma(G)$, which can be seen by considering the characters $\chi\otimes\chi_{\text{triv}}$ and $\chi_{\text{triv}} \otimes\chi$. So it suffices to show that for any primes $p \in \pi(A)$ and $q\in \pi(B)$, there is an edge $pq$ in $\Gamma(G)$. It is a basic fact that $\Delta(G) = \Delta(A) * \Delta(B)$. It follows that $pq$ is an edge of $\Delta(G)$, a spanning subgraph of $\Gamma(G)$, so $pq$ is an edge of $\Gamma(G)$. Therefore inclusion (\ref{tag:**}) holds. 
\end{proof}

\begin{prop}\label{prop:realization}
    Each of the possible nonempty triangle-free codegree graphs listed in $(\ref{tag:2})$ occurs as the codegree graph of infinitely many groups.
\end{prop}

\begin{proof}
    The null graph is the codegree graph only of the trivial group. The graph $\mathbf K_1$ occurs for $p$-groups.
    
%The three disconnected graphs are $\mathbf K_1 + \mathbf K_1$, $\mathbf K_2 + \mathbf K_1$, and $\mathbf K_2 + \mathbf K_2$. $\mathbf K_1 + \mathbf K_1$ and $\mathbf K_2 + \mathbf K_1$ occur as $\Gamma(G)$ if and only if $G$ is a Frobenius or $2$-Frobenius group, and $|\pi(G)|$ is $2$ or $3$ respectively. It is well-known that there are infinitely many Frobenius groups $G$ with $|\pi(G)| = n$, for fixed $n > 1$. Indeed, for any $n-1$ distinct primes $r_1, \dots, r_{n - 1}$, set $m = r_1\dots r_{n - 1}$. By Dirichlet's Theorem, there are infinitely many primes $p$ with $p \equiv 1\mod m$. In this case, $\Aut(C_p) \cong C_{p - 1}$, and we may form $G_p = C_p \rtimes C_m$, with the action of $C_m$ on $C_p$, given by $C_m \hookrightarrow \Aut(C_p)$, fixed point free. These groups are solvable, as they are built from cyclic groups.

    The three disconnected graphs are $\mathbf K_1+\mathbf K_1$, $\mathbf K_2+\mathbf K_1$, and $\mathbf K_2+\mathbf K_2$. By Proposition~\ref{GK+} and Corollary~\ref{cor:GC-disc-iff-GE-disc}, these occur precisely when $G$ is a Frobenius or $2$-Frobenius group and the two components of $\Delta(G)$ have sizes $(1,1)$, $(2,1)$, and $(2,2)$, respectively.

    We first realize $\mathbf K_1+\mathbf K_1$ and $\mathbf K_2+\mathbf K_1$. Let $r_1,\dots,r_{n-1}$ be distinct primes, where $n=2$ or $3$, and set $m=r_1\cdots r_{n-1}$. By Dirichlet's theorem, there are infinitely many primes $p$ such that $p\equiv1\pmod m$. For each such $p$, let $G_p=C_p\rtimes C_m$, where $C_m$ acts fixed point freely on $C_p$. Then $\Delta(G_p)=\Gamma(G_p)=\mathbf K_1+\mathbf K_{n-1}$. Thus $n=2$ gives $\mathbf K_1+\mathbf K_1$, while $n=3$ gives $\mathbf K_2+\mathbf K_1$.

    For $\mathbf K_2+\mathbf K_2$, fix distinct primes $r$ and $s$ and set $m=rs$. Choose distinct primes $p$ and $q$ such that $p\equiv q\equiv1\pmod m$, and choose embeddings of $C_m$ into both $\operatorname{Aut}(C_p)$ and $\operatorname{Aut}(C_q)$. Let $C_m$ act diagonally on $C_p\times C_q$ through these embeddings, and set $G=(C_p\times C_q)\rtimes C_m$. This action is fixed point free, so $G$ is a Frobenius group with $\Delta(G)=\Gamma(G)=\mathbf K_2+\mathbf K_2$. Varying $p$ and $q$ gives infinitely many such groups.

    We have $\Gamma(G)=\mathbf K_2$ if and only if $|\pi(G)|$ is $2$, and $G$ is not Frobenius or $2$-Frobenius. Of course, this occurs infinitely often, for example take $G=C_n$ with $|\pi(n)|=2$. If $H$ is Frobenius or $2$-Frobenius with $|\pi(H)|=2$, and $p$ is a prime not in $\pi(H)$, then Corollary \ref{cor:prod=join} shows $G=H\times C_p$ has $\Gamma(G)=\mathbf P_3$. This occurs infinitely often because $\mathbf K_1+\mathbf K_1$ does. A classification of groups with $\Gamma(G) = \mathbf C_5$ is given by Chen-Du-Li in \cite{ChenDuLi2025CodegreeGraphs}, from which it follows that this occurs infinitely often.
    
    It remains only to realize $\mathbf P_4$ and $\mathbf C_4$. While groups yielding the graph $\mathbf P_4$ cannot be easily classified, in finding an example it is sufficient to employ the coming Proposition $\ref{cor:c4-lF2}$, which is primarily used in the classification of groups yielding these codegree graphs with low Fitting lengths. It states that if $\ell_F(G)\le2$, then $\Delta(G)=\Gamma(G)$. It therefore suffices to provide an infinite family of Fitting length two groups attaining element order graph $\mathbf P_4$. Take the groups $G_p = C_p \rtimes ((C_3 \rtimes C_2) \times C_5)$, taken over primes $p\equiv 1\mod 10$. Take these such that $C_3 \rtimes C_2 \cong S_3$ with the usual action. Write $C_p = \langle a \rangle$, $C_3 = \langle b \rangle$, $C_2 = \langle t \rangle$, and $C_5 = \langle d \rangle$. Then the action on $C_p$ is given by $b : a \mapsto a$, $t: a \mapsto a^{-1}$, and $d : a \mapsto a^\lambda$ for some fixed $\lambda\in \F_p^\times$ of order $5$. We can compute $F(G) \cong C_p \times \langle b \rangle$ and $G/F(G)\cong C_{10}$, so $\ell_F(G)=2$. Thus $\Gamma(G_p) = \Delta(G_p) = \mathbf P_4$.

    For the graph $\mathbf C_4$, take two solvable Frobenius groups $A$ and $B$, as above, with disjoint sets $\pi(A)$ and $\pi(B)$, each of size $2$. From Corollary~\ref{cor:prod=join}, it follows that $\Gamma(A\times B) = \Gamma(A) * \Gamma(B) = \Delta(A) * \Delta(B) = (\mathbf K_1 + \mathbf K_1) * (\mathbf K_1 + \mathbf K_1) = \mathbf C_4$, since $A$ and $B$ have the same element order and codegree graphs due to Corollary \ref{cor:GC-disc-iff-GE-disc}.
\end{proof}

We now turn to the problem of classifying groups with triangle-free codegree graphs. Several graphs in (\ref{tag:2}) yield elementary criteria describing from which groups they arise as the codegree graph. It follows from the proof of Proposition~\ref{prop:realization} that the interesting cases are $\mathbf P_3$, $\mathbf P_4$, and $\mathbf C_4$, noting that $\mathbf C_5$ is solved in \cite{ChenDuLi2025CodegreeGraphs}.

If $\ell_F(G) = 1$, $G$ is nilpotent and therefore both $\Delta(G)$ and $\Gamma(G)$ are complete graphs. We now show that, for groups $G$ with Fitting length $\ell_F(G)$ equal to $2$, this classification problem reduces to the analogous one concerning the element order graph. We state some preliminary results.

\begin{lemma} \label{lemma:syl-normal}
    Suppose $p$ and $q$ are primes in $\pi(G)$ such that $pq$ is not an edge of $\Delta(G)$. If a Sylow $p$- or $q$-subgroup of $G$ is normal, then $pq$ is not an edge of $\Gamma(G)$.
\end{lemma}

\begin{proof}
    Suppose $P\trianglelefteq G$ is a Sylow $p$-subgroup and $Q$ is a Sylow $q$-subgroup. Since $pq$ is not an edge of $\Delta(G)$, $Q$ acts on $P$ fixed point freely by Lemma~\ref{lemma:FPF P-sylow}. Let $\chi\in \Irr(G)$. If $P \not\le\ker\chi$, then $q\nmid \cod (\chi)$ by Lemma~\ref{lemma:2.5-CDL}. If $P\le \ker\chi$, then $\chi$ is inflated from an irreducible character of $G/P$, and $p\nmid |G/P|$ implies $p\nmid \cod (\chi)$. In either case, $pq \nmid \cod(\chi)$.
\end{proof}

\begin{lemma}\label{prop:fit-2-converse}
    Let $G$ be a solvable group with $\ell_F(G) = 2$. If $pq$ is not an edge of $\Delta(G)$, then $pq$ is not an edge of $\Gamma(G)$.
\end{lemma}

\begin{proof}
    Since $\ell_F(G) = 2$, the quotient $G / F(G)$ is nilpotent, and therefore distinct Sylow subgroups commute. We claim that $pq\nmid |G/F(G)|$. Suppose not, then there is an element of order $pq$ in $G/F(G)$, which we lift to an element of $G$ with order divisible by $pq$, a contradiction. Without loss of generality, $p\nmid |G / F(G)|$. Then there is a Sylow $p$-subgroup $P$ contained in $F(G)$. Since $F(G)$ is nilpotent, $P$ is the unique Sylow $p$-subgroup of $F(G)$, therefore $P \operatorname{char} F(G)$. Since $F(G)\trianglelefteq G$, we get $P \trianglelefteq G$. From Lemma \ref{lemma:syl-normal}, since $pq\notin\Delta(G)$ and $P\trianglelefteq G$, we get $pq\notin\Gamma(G)$, as desired.
\end{proof}
The following proposition quickly follows from this lemma:
\begin{prop} \label{cor:c4-lF2}
    Let $G$ be a solvable group with $\ell_F(G) \le 2$. Then $\Delta(G) = \Gamma(G)$.
\end{prop}
\begin{proof}
    If $\ell_F(G)=1$ then $G$ is nilpotent, in which case $\Delta(G)$ is complete and hence so is $\Gamma(G)$. For $\ell_F(G)=2$, notice that in this scenario Lemma~\ref{prop:fit-2-converse} is equivalent to $\Gamma(G) \subseteq \Delta(G)$. This yields equality when taken with the general graph inclusion $\Delta(G) \subseteq \Gamma(G)$.
\end{proof}
In light of Proposition~\ref{cor:c4-lF2}, giving a classification of solvable groups of Fitting length $2$ with element order graph one of $\mathbf P_3$, $\mathbf P_4$, or $\mathbf C_4$ is the same as giving a classification of the solvable groups whose codegree graphs are the same.

First we consider the case $\Gamma(G) = \Delta(G) = \mathbf C_4$. In this case, the Fitting length of $G$ is bounded by \[
    \ell_F(G) \le 5,
\]
as shown in \cite{AlekseevaKondratiev2016}. The case $\ell_F(G) = 1$ cannot occur, since $\mathbf C_4$ is not complete.

\begin{lemma}\label{lemma:action-edge}
    Let $P\trianglelefteq G$ be a Sylow $p$-subgroup and let
    $Q\in\Syl_q(G)$, where $p\ne q$. Then $pq$ is an edge of $\Delta(G)$ if and only if $C_P(x)\ne1$ for some $1\ne x\in Q$.
\end{lemma}

\begin{proof}
    Commuting elements of orders $p$ and $q$ give an element of
    order $pq$. Conversely, if $G$ contains an element of order
    $pq$, its nontrivial $p$- and $q$-parts commute. The $p$-part lies in $P$, and after conjugating the $q$-part into $Q$, the $p$-part remains in $P$ because $P\trianglelefteq G$.
\end{proof}

\begin{prop}\label{prop:c4-lF2-classified}
    Let $G$ be a solvable group with $\ell_F(G) = 2$. Then $\Delta(G) = \Gamma(G)= \mathbf C_4$ if and only if \[
        G\cong (A\times C)\rtimes (B\times D),
    \]
    where $A$, $B$, $C$, and $D$ are nontrivial $a$-, $b$-, $c$-, and $d$- groups respectively, where the actions $B\lcirclearrowright A$ and $D\lcirclearrowright C$ are fixed point free, while the actions $B\lcirclearrowright C$ and $D\lcirclearrowright A$ are not fixed point free. Moreover, $F(G) = A\times C$ and $G/F(G) = B\times D$.
\end{prop}

\begin{proof}
    Take $G$ as above such that $\Delta(G) = \mathbf C_4$, with edges $ac$, $ad$, $bc$, $bd$. Thus the Hall $\{a,b\}$- and $\{c,d\}$-subgroups contain no elements of order $ab$ and $cd$, respectively. Therefore they have disconnected prime graphs, so by Proposition~\ref{GK+} they are Frobenius or $2$-Frobenius groups. They cannot be $2$-Frobenius, since the Fitting length of a $2$-Frobenius group is $3$. Without loss of generality, write the Hall subgroups as $H_1 = A\rtimes B$ and $H_2 = C\rtimes D$, where $B \lcirclearrowright A$ and $D\lcirclearrowright C$ are fixed-point-free actions, and $A,B,C,D$ are respectively $a,b,c,d$-groups.

    We claim that the Fitting subgroup is \[F(G) = O_a(G) \times O_c(G),\tag{3}\label{tag:fit}\] that is, $O_b(G) = O_d(G) = 1$. Suppose $O_b(G) \ne 1$. Since $O_b(G) \trianglelefteq H_1$, it must either contain or be contained in the Frobenius kernel $A$, which is impossible.

    Moreover, there is a Sylow $a$- and a Sylow $c$-subgroup contained in $F(G)$. Suppose not; then $a\in \pi(G/F(G))$. Also $b\in \pi(G/F(G))$ since $O_b(G) = 1$. Since $\ell_F(G) = 2$, $G / F(G)$ is nilpotent, thus distinct Sylow subgroups commute. It is clear that the prime graph of a nilpotent group is complete, so the edge $ab$ appears in $\Delta(G/F(G))$, and therefore also in $\Delta(G)$, a contradiction. Thus in the expression $(\ref{tag:fit})$, both factors are Sylow subgroups.

    It follows that the orders of $F(G)$ and $G/F(G)$ are coprime, so we may write \[
        G \cong F(G)\rtimes G/F(G).
    \]
    Moreover, $H:=G/F(G)$ is nilpotent, with primes $b,d$, so we may write $H = X\times Y$ for $X\in \operatorname {Syl}_b(H)$, $Y\in \operatorname{Syl}_d(H)$. This gives the structure \[
        G\cong (U \times W) \rtimes (X\times Y),
    \]
    where $U = O_a(G)$ and $W = O_c(G)$, so it remains only to specify the actions. The actions can be read off from the prime graph using Lemma \ref{lemma:FPF P-sylow}. We describe the action below. Relabeling $U,W,X,Y$ as $A,C,B,D$, respectively, gives \[
        G\cong (A\times C)\rtimes (B\times D),
    \]
    where $B\lcirclearrowright A$ and $D\lcirclearrowright C$ are fixed point free, while $B\lcirclearrowright C$ and $D\lcirclearrowright A$ each have a nontrivial fixed point. Therefore $F(G)=A\times C$ and $G/F(G)=B\times D$.
\end{proof}

Now we proceed to the case $\mathbf P_3$. Let $G$ be a solvable group with $\Delta(G) = \mathbf P_3$, and in this section fix the graph $a - b - c$. Due to Proposition~\ref{GK+}, a solvable group $G$ has $\Delta(G) = \mathbf P_3$ if and only if $|\pi(G)| = 3$, $G$ is not Frobenius or $2$-Frobenius, and $G$ has a Hall $\{a,c\}$-subgroup which is Frobenius or $2$-Frobenius, while all of its Hall $\{a,b\}$- and $\{b,c\}$-subgroups are not Frobenius or $2$-Frobenius.

In the case $\ell_F(G) = 2$, it is possible to give a complete classification of such groups. Moreover, in this case Proposition~\ref{cor:c4-lF2} implies that this is equivalent to classifying groups with $\Gamma(G) = \mathbf P_3$.

\begin{prop}\label{prop: l2-solv-GE=P3}
    Let $G$ be a solvable group with $\pi(G) = \{a,b,c\}$ and $\ell_F(G) = 2$. Then $\Delta(G) = \Gamma(G) = \mathbf P_3$ if and only if $G$ satisfies one of the following, after possibly interchanging $a$ and $c$. \begin{itemize}
        \item[(1)] $G\cong A\rtimes (B\times C)$, where $C\lcirclearrowright A$ is fixed point free and $B\lcirclearrowright A$ is not fixed point free.
        \item[(2)] $G\cong (A\times B)\rtimes C$, where $C\lcirclearrowright A$ is fixed point free and $C\lcirclearrowright B$ is not fixed point free.
        \item[(3)] $G\cong A\rtimes(B\rtimes C)$, with $1\ne B_0\amslneq B$, $B_0\trianglelefteq B\rtimes C$, $[B,C]\le B_0$, $F(G)=A\times B_0$, and $C\lcirclearrowright A$ fixed point free, while $B\lcirclearrowright A$ is not fixed point free.
    \end{itemize}
    Here, $A,B$, and $C$ are respectively $a$-, $b$-, and $c$-groups.
\end{prop}

\begin{proof}
    Since $F(G)$ and $G/F(G)$ are both nilpotent, the subgraphs $\Delta(F(G))$ and $\Delta(G/F(G))$ are cliques in $\Delta(G)$, so the possibilities for $(\pi(F(G)), \pi(G/F(G)))$ are $(a,bc)$, $(ab,c)$, $(ab,bc)$. The first two cases are standard and correspond to cases $1$ and $2$ in the statement. Consider the third case. 
    Write $A = O_a(G)$ and $B_0 = O_b(G)$. Then $F(G) = A\times B_0$, and $A\in \Syl_a(G)$. We can write $G\cong A\rtimes H$ with $H\in \Hall_{b,c}(G)$. Since $H\cap F(G)=B_0$, we have \[
        H/B_0\cong G/F(G).
    \]
    The latter is a nilpotent $\{b,c\}$-group containing both primes, so for $B\in\Syl_b(H)$ and $C\in\Syl_c(H)$, \[
    H/B_0\cong B/B_0\times C.
    \] In particular, $B_0\amslneq B$, $B_0\trianglelefteq B\rtimes C$, and $[B,C]\le B_0$.

    Conversely, suppose that the conditions in case~$(3)$ hold. Since $B_0\amslneq B$, the quotient \[
        G/F(G)\cong B/B_0\times C 
    \] contains an element of order $bc$, so $bc$ is an edge of $\Delta(G)$. The action $B\lcirclearrowright A$ is not fixed point free, so $ab$ is an edge, while the fixed-point-free action $C\lcirclearrowright A$ implies that $ac$ is a non-edge. Therefore $\Delta(G)=\mathbf P_3$, and Proposition~\ref{cor:c4-lF2} gives $\Gamma(G)=\Delta(G)$.
\end{proof}

Finally, we consider the case $\mathbf P_4$. Let $G$ be a finite solvable
group with $\pi(G)=\{a,b,c,d\}$, where the four primes are distinct.
For each pair of distinct primes $p,q\in\pi(G)$, choose a Hall
$\{p,q\}$-subgroup $H_{pq}$ of $G$. Then $\Delta(G)$ is the path
$a-b-c-d$ if and only if both of the following conditions hold:
\begin{enumerate}
\item Each of $H_{ac}$, $H_{ad}$, and $H_{bd}$ is Frobenius or
$2$-Frobenius.
\item None of $H_{ab}$, $H_{bc}$, and $H_{cd}$ is Frobenius or
$2$-Frobenius.
\end{enumerate}
Indeed, by Hall's theorem for finite solvable groups, every
$\{p,q\}$-subgroup of $G$ is contained in a conjugate of $H_{pq}$.
Applying this to cyclic subgroups of order $pq$, we see that $G$ has an
element of order $pq$ if and only if $H_{pq}$ does. Since
$\pi(H_{pq})=\{p,q\}$, the absence of such an element is equivalent to
$\Delta(H_{pq})$ being disconnected. By Proposition~\ref{GK+}, this
occurs if and only if $H_{pq}$ is Frobenius or $2$-Frobenius.
Applying this equivalence to the six pairs proves the criterion.

In the case $\ell_F(G) = 2$, it is possible to give a complete classification of such groups. Moreover, in this case Proposition~\ref{cor:c4-lF2} implies that this is equivalent to classifying groups with $\Gamma(G) = \mathbf P_4$.

\begin{prop}\label{prop: l2-solv-GE=P4}
    Let $G$ be a solvable group with $\pi(G) = \{a,b,c,d\}$ and $\ell_F(G) = 2$. Then $\Delta(G) = \Gamma(G) = \mathbf P_4$ if and only if $G\cong (A\times B)\rtimes (C\times D)$, where $A,B,C,D$ are nontrivial $a$-, $b$-, $c$-, and $d$-groups, respectively, $F(G)=A\times B$, and $G/F(G)\cong C\times D$. The actions $C\lcirclearrowright A$, $D\lcirclearrowright A$, and $D\lcirclearrowright B$ are fixed point free, while $C\lcirclearrowright B$ is not fixed point free.
\end{prop}

\begin{proof}
    Since $F(G)$ and $G/F(G)$ are nilpotent, $\pi(F(G))$ and $\pi(G/F(G))$ each induce a clique in $\Delta(G)$. Thus, after possibly reversing the path, $\pi(F(G))=\{a,b\}$ and $\pi(G/F(G))=\{c,d\}$. As in the proof of Proposition~\ref{prop:c4-lF2-classified}, it follows that $G\cong(A\times B)\rtimes(C\times D)$, with $F(G)=A\times B$ and $G/F(G)\cong C\times D$. Reading off the actions from the edges and non-edges, the non-edges $ac$, $ad$, and $bd$ give that $C\lcirclearrowright A$, $D\lcirclearrowright A$, and $D\lcirclearrowright B$ are fixed point free, while the edge $bc$ gives that $C\lcirclearrowright B$ is not fixed point free. The converse follows from the same argument, together with Proposition~\ref{cor:c4-lF2}.
\end{proof}

Given the previous discussion and Propositions~\ref{prop:c4-lF2-classified},~\ref{prop: l2-solv-GE=P3}, and~\ref{prop: l2-solv-GE=P4}, the problem of classifying groups with triangle-free codegree graphs is completed for all groups $G$ with $\ell_F(G) \le 2$. It remains only to classify groups with $\ell_F(G) \ge 3$ whose codegree graph is $\mathbf C_4$, $\mathbf P_3$, or $\mathbf P_4$.

\section*{Acknowledgments}
This research was conducted by Samarth Das, Thomas Kunz, Liam May, and Merlin Phillips during the Summer of 2026 under the supervision of Yong Yang. The work was supported by the NSF under grant DMS-2447229 as well as Jane Street. The authors gratefully acknowledge the financial support of NSF and Jane Street, and thank Texas State University for providing a great working environment and support. Yang was also supported by a grant from the Simons Foundation (\#918096, to YY). Liam was also partially supported by the MIT Department of Mathematics.

\section*{Disclosure Statement}
The authors declare that they have no competing interests and no conflicts of interest.

\section*{Data Availability Statement} Data sharing is not applicable to this article, as no data sets were generated or analysed during the current study.

\newpage
\bibliographystyle{amsalpha}
\bibliography{Bibliography}

\end{document}